\documentclass[a4paper]{amsart}

\usepackage{amsmath,amssymb,amsthm}
\usepackage[all]{xy}
\usepackage{graphicx}
\usepackage[colorlinks=true,backref=page]{hyperref}
\usepackage[utf8]{inputenc}

\newtheorem{theorem}{Theorem}[section]
\newtheorem*{theorem*}{Theorem}
\newtheorem{proposition}[theorem]{Proposition}
\newtheorem{lemma}[theorem]{Lemma}
\newtheorem{corollary}[theorem]{Corollary}

\theoremstyle{definition}
\newtheorem{definition}[theorem]{Definition}
\newtheorem{example}[theorem]{Example}

\newtheorem{problem}[theorem]{Problem}
\newtheorem{question}[theorem]{Question}

\theoremstyle{remark}
\newtheorem{remark}[theorem]{Remark}

\numberwithin{equation}{section}

\newcommand{\N}{\mathbb{N}}
\newcommand{\Z}{\mathbb{Z}}

\newcommand{\C}{\mathbb{C}}
\newcommand{\TC}{\mathsf{TC}}
\newcommand{\TCD}{\mathsf{TC}^\mathcal{D}}
\newcommand{\cat}{\mathsf{cat}}

\newcommand{\ord}{\mathsf{ord}}

\newcommand{\Tor}{\mathrm{Tor}}

\newcommand{\Map}{\mathrm{Map}}

\newcommand{\colim}{\mathrm{colim}}
\newcommand{\Th}{\mathrm{Th}}
\newcommand{\BP}{\mathrm{BP}}

\title[The topological complexity of lens spaces]{A strong lower bound for the topological complexity of lens spaces}

\author[Y. Minowa]{Yuki Minowa}
\address{Faculty of Mathematics, Kyushu University, Fukuoka, 819-0395, Japan}
\email{y-minowa@math.kyushu-u.ac.jp}

\date{\today}



\begin{document}

\begin{abstract}
  Topological complexity is a numerical homotopy invariant that measures the instability of motion planning in a space. We obtain a strong lower bound for the topological complexity of lens spaces using Brown-Peterson cohomology. As an application, for a finite group we determine the asymptotic behavior of a sequence of topological complexities of its Milnor constructions.
\end{abstract}

\maketitle

\section{Introduction}\label{intro}

\emph{Topological complexity} is a numerical homotopy invariant introduced by Farber \cite{F} to describe the instability in the motion planning problem in robotics. Let $\mathcal{P} X$ denote the space of continuous paths $\gamma \colon [0, 1] \to X$, and consider a map
\[
\Pi\colon \mathcal{P}X \to X^2,\quad\gamma \mapsto \left(\gamma(0),\gamma(1) \right).
\]
The topological complexity of a space $X$, denoted by $\TC(X)$, is defined as the minimal integer $n$ such that $X^2$ is covered by $n+1$ open sets admitting local section of $\Pi$. If such an integer does not exist, then we set $\TC(X)=\infty$.

Since its introduction, topological complexity has been studied intensely in several contexts, and has been generalized in several directions. Among them, one of the core interests is a description of the topological complexity of a non-simply connected space in terms of its fundamental group. Costa and Farber \cite{CF} adapted a method from group cohomology and formulated a first cohomology class called \emph{canonical class}. This approach has since been widely used in the study of topological complexity \cite{BCE, ACGHV, CV, EFMO, FGLO1, FM, Min}. In parallel, the topological complexity of  aspherical spaces has also received considerable attention \cite{Dr1, Dr2, DS, FM, Gr1, Gr2, Kn1, Kn2}.

Meanwhile, the topological complexity of lens spaces $L^m_q = S^m/(\Z/q)$ has attracted interest since this invariant was first formulated. Farber, Tabachnikov and Yuzvinsky \cite{FTY} proved that for $m\ne 1,3,7$, $\TC(\mathbb{RP}^{m})$ equals the immersion dimension of $\mathbb{RP}^{m}$, a longstanding subject of interest in algebraic topology (see \cite{D91} for a survey). Extending this result, Gonz\`{a}lez \cite{Go05} provided an alternative description of the topological complexity of lens spaces in terms of an \emph{axial map}. Farber and Grant \cite{FG} provided a lower bound for $\TC(L^m_q)$ using mod $p$ cohomology. Notably, they proved:

\begin{theorem*}
    [\text{\cite[Theorem 13]{FG}}]
    Let $p$ an odd prime, and let $k$ be an integer with a $p$-adic expansion $k = k_0+k_1 p+\cdots +k_l p^l$. If each digit satisfies $k_i \le (p-1)/2$, then $\TC(L^{2k+1}_p) = 4k+1$.
\end{theorem*}
\noindent
For $q$ a higher power of $2$, sharper lower bounds have been obtained using the Brown-Peterson cohomology \cite{GVW, GZ}. However, these arguments requires strong assumptions on $2$-exponent, and thus covers a narrower range than the corresponding result for $\mathbb{RP}^{m}$. One possible reason is that the relevant properties of axial maps have been still not well understood. For related results, see also \cite{Dau, GV, GL, GVe, IM}.

In this paper, we study the topological complexity of mod $p$ lens spaces for $p$ odd prime. By investigating the property of axial maps, we identify an underlying duality. We then compute the (truncated) Brown-Peterson cohomology of a product of lens spaces and obtain a sharp lower bound. To state the result, we set notation. For a formal Laurent series $f(z) = \sum_{i = -N}^{\infty} a_i z^i$, we write its coefficients by
\[
[z^i]f(z) := 
\begin{cases}
a_i & (i\ge -N) \\
0 & (i< -N).
\end{cases}
\]
For an integer $k$, let $s = s(k)$ denote the $p$-exponent of $\binom{2k}{k}$. By Kummer's theorem, $s$ is equal to the number of carries of $k+k$ in base $p$, and so the above theorem considers the $s=0$ case. For $s\ge 1$, let $u\ge 0$ be the minimal integer such that
\[
    [z^{k-u}]\frac{(1-z^{p-1})^{(p-1)s}}{(1-z)^{k+2p-3+(p-1)s}}\not\equiv 0 \pmod {p^{s+1}}.
\]
We shall see that such $u$ exists in the range $0\le u\le (p-1)s+2p-4$. Denoting the floor function by $\lfloor x \rfloor$, we also set
\[
\delta_u:= \begin{cases}
    1 & \left(u+1\equiv 0 \pmod {p-1}\text{ and } \left\lfloor\dfrac{u+1}{p-1}\right\rfloor \equiv 0 \pmod {p-2}\right)\\
    0 & (\text{else}),
\end{cases}
\]
and define functions $\alpha, \beta\colon\N\to\Z$ by
\begin{equation}
    \label{alpha beta}
    \begin{split}
    &\alpha(k)=
    \begin{cases}
        (p-1)s+\left\lfloor\dfrac{u+1}{p-1}\right\rfloor+\left\lfloor\dfrac{u+1}{(p-1)(p-2)}\right\rfloor-\delta_u & (s\ge1)\\
        0 & (s=0)
    \end{cases}\\
    &\beta(k)=
    \begin{cases}
        (\alpha(k)-(p-1)s+2)(p-2)-u & (s\ge1)\\
        0 & (s=0)
    \end{cases}\\
    \end{split}
\end{equation}

\begin{theorem}
    \label{main 1}
    For an integer $k\ge p-1$, there is an inequality 
    \[
    \TC(L^{2(k+\alpha(k)+\beta(k))+1}_p) \ge 4k-2(p-1)\alpha(k)+2\left(\beta(k)-\left\lfloor\dfrac{\beta(k)}{p}\right\rfloor\right)+1.
    \]
\end{theorem}
\noindent
Observe that our bound is similar in form to the one obtained in \cite[Theorem 1.1]{D} for real projective spaces. The following comparison illustrates the strength of our lower bound. For an integer $m$, let $D_p(m)$ denote 
\[
\max\left\{ 4k-2(p-1)\alpha(k)+2\left(\beta(k)-\left\lfloor\dfrac{\beta(k)}{p}\right\rfloor\right)+1 \;\middle|\; m \ge k+\alpha(k)+\beta(k) \right\},
\]
and $E_p(m)$ the best lower bound of $\TC(L^{2m+1}_p)$ obtainable from \cite[Theorem 11]{FG}. The following table compares their values for $p =3, 5$, $m = 235+i$ and $0\le i \le 9$.

\begin{table}[htbp]
    \centering
    \caption{}\label{ex intro}
    \renewcommand{\arraystretch}{1.2}
    \addtolength{\tabcolsep}{2pt}
    \begin{tabular}{c|cccccccccc}
      $i$&$0$&$1$&$2$&$3$&$4$&$5$&$6$&$7$&$8$&$9$\\\hline
      $D_3(m)$&$905$&$905$&$905$&$905$&$905$&$905$&$905$&$917$&$973$&$977$\\
      $E_3(m)$&$485$&$485$&$485$&$485$&$485$&$485$&$485$&$485$&$973$&$977$\\\hline
      $D_5(m)$&$881$&$885$&$885$&$885$&$897$&$897$&$903$&$907$&$907$&$907$\\
      $E_5(m)$&$749$&$749$&$749$&$749$&$749$&$749$&$749$&$749$&$749$&$749$
    \end{tabular}
\end{table}
\noindent
We will show later that $\TC(L^{2m+1}_p)\ge D_p(m)\ge E_p(m)$ for all $m\ge p-1$, and explain why $D_3(242)$ is nearly twice $E_3(242)$.

As an application, we consider an invariant of a (discrete) group and its asymptotic behavior. Kishimoto and the author \cite{KM} introduced an invariant  called \emph{topological complexity sequence}. For $k\ge 0$, let $E_kG$ denote the $(n+1)$-fold join of $G$. The group $G$ acts diagonally on $E_kG$, and this action is free. The $k$-th Milnor construction of $G$ is defined by $B_kG=E_kG/G$, and the classifying space $BG$ is given as the colimit of a natural sequence $*=B_0G\subset B_1G\subset B_2G\subset\cdots$.
\begin{definition}
  The \emph{topological complexity sequence} of a group $G$ is $\{\TC^{k}(G) := \TC(B_kG)\}_{k\ge 1}$.
\end{definition}
\noindent
For $G$ with infinite cohomological dimension, this sequence is weakly increasing and unbounded. For $n\ge 1$, the growth function of the topological complexity sequence of $G$ is defined as
\[
  \alpha_G\colon\N\to\Z,\quad n\mapsto|\{k\ge 1\mid\TC^k(G)\le n\}|.
\]
This function satisfies $\lfloor n/2 \rfloor \le\alpha_G(n)\le n$. They described the asymptotic behavior of $\alpha_G(n)$ for a finite group of even order.
\begin{proposition}
    [\text{\cite[Corollary 1.5]{KM}}]
  Let $G$ be a finite group of even order. Then
  \[
    \lim_{n\to\infty}\frac{\alpha_G(n)}{n}=\frac{1}{2}.
  \]
\end{proposition}
\noindent
We settle the remaining cases.
\begin{theorem}
    \label{main 2}
  Let $G$ be a nontrivial finite group. Then
  \[
    \lim_{n\to\infty}\frac{\alpha_G(n)}{n}=\frac{1}{2}.
  \]
\end{theorem}

This paper is structured as follows. Section \ref{pre} recalls preliminary results on the topological complexity of lens spaces, reviewing the equivalent notions of axial maps and skew maps. Section \ref{sk} establishes a duality of two skew maps. Section \ref{bp} computes the $2$-truncated Brown-Peterson cohomology of lens spaces and their products. Section \ref{lb} proves Theorem \ref{main 1}, and Section \ref{seq} proves Theorem \ref{main 2}. Finally, Section \ref{rem} lists some remarks and problems that could lead to further investigation.

\subsection*{Notation and conventions}

Throughout this paper, all spaces are assumed to be path-connected and well-pointed. For an integer $i$, we denote its $p$-adic valuation by $\ord_p(i)$.

\subsection*{Acknowledgement}

The author is grateful to Daisuke Kishimoto for his valuable comments. He also thanks Mark Grant and Masaki Kameko for fruitful discussions. The author was supported by JSPS KAKENHI Grant Number JP26KJ0241.

\subsection*{Use of AI}

The author used ChatGPT to assist with literature searches, mathematical discussions, numerical analysis, and language editing. He independently checked the text and results, developed the arguments further, and takes full responsibility for the paper.

\section{Preliminaries}\label{pre}

We briefly review an essential property of topological complexity. For a space $X$, \emph{Lusternik-Schnirelmann category} $\cat(X)$ is defined as the minimal integer $n$ such that $X$ is covered by $n+1$ open sets $U_0,\cdots, U_n$ with the property that each inclusion $U_i\to X$ is null-homotopic. If such an integer does not exist, then we set $\cat(X)=\infty$.

\begin{proposition}
    \text{\cite[Theorem 5]{F}}
    \label{tc cat}
    If $X$ is path-connected and paracompact, then one has $\cat(X)\le \TC(X)\le 2\cdot\cat(X)$.
\end{proposition}
\noindent
For an integer $m\ge 0$, it is well known that $\cat(L^{2m+1}_p)=2m+1$. Then by the above proposition, we get $2m+1\le \TC(L^{2m+1}_p)\le 4m+2$. Moreover, this upper bound can be improved by $1$.

\begin{proposition}
    \text{\cite[Corollary 10]{FG}}
    \label{tc lens ev1}
    For an integer $m\ge 0$, there are inequalities $2m+1\le \TC(L^{2m+1}_p)\le 4m+1$.
\end{proposition}
\noindent
Another important property of $\TC(L^{2m+1}_p)$ is weak monotonicity.
\begin{proposition}
    \text{\cite[Example 5]{GV}}
    \label{lens mono}
    If $m'\le m$, then $\TC(L^{2m'+1}_p) \le \TC(L^{2m+1}_p)$.
\end{proposition}

We then recall the concept of axial maps, which provides the main tool for computing $\TC(L^{2m+1}_p)$. For a prime $p$, we set $\omega = e^{2\pi i/p} \in \C$ and regard $\Z/p$ as a subgroup $\langle \omega \rangle \subset S^1 \subset \C$. For an integer $m\ge 0$, we equip $\C^{m+1}$ with $\Z/p$-action by the left translation. Note that the action on the unit sphere $S^{2m+1}$ is free, inducing a universal covering $\Z/p \to S^{2m+1} \to L^{2m+1}_p$. Then the sequence of inclusions $\C^1\subset \C^2 \subset \cdots$ induces $L^{2m+1} \hookrightarrow \colim L^{2m+1}_p = L^{\infty}_p$. Note that $L^{\infty}_p$ is a $K(\Z/p, 1)$-space and the group multiplication $\Z/p\times \Z/p \to \Z/p$ induces the classifying map $L^{\infty}_p\times L^{\infty}_p \to L^{\infty}_p$, which is unique up to homotopy.

\begin{definition}
    \label{axial}
    For integers $l, m,n\ge0$, a \emph{mod $p$ axial map} is a map $\mu\colon L^{2l+1}_p\times L^{2m+1}_p \to L^{2n+1}_p$ such that there exists a homotopy commutative diagram
    \[
    \xymatrix{
        L^{2l+1}_p\times L^{2m+1}_p \ar^-{\mu}[r]\ar@{^{(}->}[d] & L^{2n+1}_p \ar@{^{(}->}[d]\\
        L^{\infty}_p\times L^{\infty}_p \ar[r] & L^{\infty}_p,
    }
    \]
    where the bottom row is the above classifying map.
\end{definition}
\noindent
Note that the restriction $\mu|_{L^{2l+1}_p\times \ast}\colon L^{2l+1}_p\to L^{2n+1}_p$ and $\mu|_{\ast\times L^{2m+1}_p}\colon L^{2m+1}_p\to L^{2n+1}_p$ is homotopic to the inclusions. Therefore, it is obvious to see $m \le n$ if such $\mu$ exists. The following theorem clearly illustrates the importance of axial maps.

\begin{theorem}[\text{\cite[Theorem 2.9]{Go05}}]
    \label{lens lb}
    For an integer $m\ge0$, let $n$ be the minimal integer such that there exists a mod $p$ axial map $\mu\colon L^{2m+1}_p\times L^{2m+1}_p \to L^{2n+1}_p$. Then $\TC(L^{2m+1}_p) \ge 2n+1$.
\end{theorem}
\noindent
As an application, we give a short proof of the lower bound established in \cite{FG}.

\begin{corollary}
    \text{\cite[Theorem 11]{FG}}
    \label{mod p}
    For an integer $m$, let $k$ and $l$ be integers such that $\ord_p{\binom{k+l}{k}} = 0$ and $0\le k, l\le m$. Then $\TC(L^{2m+1}_p) \ge 2(k+l)+1$.
\end{corollary}

\begin{proof}
    Suppose that an axial map $\mu\colon L^{2m+1}_p\times L^{2m+1}_p \to L^{2(k+l)-1}_p$ exists. Denoting by $\delta$ the Bockstein homomorphism $H^\ast(-,\Z/p)\to H^{\ast+1}(-,\Z/p)$, we have
    \begin{gather*}
        H^{\ast}(L^{2(k+l)-1}_p;\Z/p) \cong \Z/p\, [z, \delta(z)]/(z^2, \delta(z)^{k+l})\\
        H^{\ast}(L^{2m+1}_p\times L^{2m+1}_p;\Z/p) \cong \Z/p\, [x, y, \delta(x),\delta(y)]/(x^2,y^2, \delta(x)^{m+1}, \delta(y)^{m+1}),
    \end{gather*}
    \noindent
    where $|x|=|y|=|z|=1$. Then since the restriction of $\mu$ to each coordinate is homotopic to the inclusion, we have $\mu^{\ast}(z) = x+y$ and so
    \[
    (\delta(x)+\delta(y))^{k+l} = (\delta(x+y))^{k+l} = \delta(z)^{k+l} = 0.
    \]
    This contradicts our assumption that
    \[
    [\delta(x)^k \delta(y)^l] (\delta(x)+\delta(y))^{k+l} = \binom{k+l}{k} \not\equiv 0 \pmod p.
    \]
    Thus by Theorem \ref{lens lb}, the claim follows.
\end{proof}
\noindent
We shall also need a $\Z/p$-equivariant description of axial maps for further use.

\begin{definition}
    \label{skew}
    For integers $l, m, n\ge 0$, a \emph{mod $p$ skew map} is a map $\kappa\colon S^{2l+1}\times S^{2m+1} \to S^{2n+1}$ such that
    \[
    \kappa(\omega^i \cdot s, \omega^j \cdot t) = \omega^{i+j}\cdot \kappa(s, t) \text{ for }s\in S^{2l+1}, t\in S^{2m+1}\text{ and }i,j \in \Z.
    \]
\end{definition}
\noindent
Observe that the restriction $\kappa|_{S^{2l+1}\times \{1\} } \colon S^{2l+1} \to S^{2n+1}, \kappa|_{\{1\}\times S(\C^m) } \colon S^{2m+1} \to S^{2n+1}$ is $\Z/p$-equivariant. Gonz\`{a}lez \cite{Go05} showed that Definitions \ref{axial} and \ref{skew} are equivalent.

\begin{proposition}[\text{\cite[Proposition 2.7]{Go05}}]
    \label{axial skew}
    A mod $p$ skew map $\kappa\colon S^{2l+1}\times S^{2m+1} \to S^{2n+1}$ exists if and only if an axial map $\mu\colon L^{2l+1}_p\times L^{2m+1}_p \to L^{2n+1}_p$ exists.
\end{proposition}

We also set notation for the canonical bundles. For $n$ integer or $\infty$, we denote by $\xi_m$ the canonical (tautological) line bundle over $\mathbb{CP}^{m}$. We also consider the quotient $\phi\colon L^{2m+1}_p = S^{2m+1}/(\Z/p) \to S^{2m+1}/S^1 = \mathbb{CP}^{m}$. Note that, for a positive integer $k$, the total space of the pullback $k (\phi^\ast \xi_{m})$ is obtained by the balanced product
\begin{equation}
        \label{cano const}
        S^{2m+1}\times \C^{k}/(\omega\cdot  t, u)\sim (t, \omega\cdot  u) \quad\text{ for }\quad t\in S^{2m+1} \text{ and } u\in \C^{k},
\end{equation}
\noindent
and the projection $S^{2m+1}\times \C^{k} \to S^{2m+1}$ induces $k (\phi^\ast \xi_n)$.

\section{Skew maps and duality}\label{sk}

In this section, we investigate a duality of two skew maps. We first consider the adjoint of skew maps. For integers $m\le n$, we denote by $\mathcal{M}_{m, n}$ the $\Z/p$-equivariant mapping space $\Map_{\Z/p}(S^{2m+1}, S^{2n+1})$. It is then straightforward to check the following proposition.

\begin{proposition}\label{skew adj}
    There is a one-to-one correspondence between mod $p$ skew maps $\kappa\colon S^{2l+1}\times S^{2m+1} \to S^{2n+1}$ and maps $\overline{\kappa}\colon S^{2l+1}\to \mathcal{M}_{m, n}$ with the property
    \[
    \overline{\kappa}(\omega\cdot  s)(t) = \omega\cdot \overline{\kappa}(s)(t) = \overline{\kappa}(s)(\omega\cdot t)
    \]
    for $s\in S^{2l+1}$ and $t\in S^{2m+1}$.
\end{proposition}
\noindent
Note that our $\mathcal{M}_{m, n}$ corresponds to $F(\C^{n-m} \mid \C^{n+1})$ in the notation of \cite{BS}. We describe the homotopy type of $\mathcal{M}_{m,n}$ in low dimensions. For a pointed space $X$, let $QX := \colim \,\Omega^i \Sigma^i X$.

\begin{proposition}
    \label{F Q equiv}
    There exists a $(4n-2m)$-equivalence
    \[
    \lambda\colon \mathcal{M}_{m, n} \to Q(L^{2n+1}_p/ L^{2(n-m)-1}_p).
    \]
\end{proposition}

\begin{proof}
    Let $\eta = (n-m)q^*(\xi_{m})$. By \eqref{cano const}, this is the same bundle as $\eta$ in \cite[(3.2)]{BS}. Observe also the bundle $\zeta$ in \cite[Section 3]{BS} is $0$-dimensional in this case. Then by \cite[(3.6) and (5.7)]{BS}, there exists a $(4n-2m)$-equivalence
    \[
    \lambda\colon \mathcal{M}_{m, n} \to Q(\Th(\eta)),
    \]
    where $\Th(\eta)$ denotes the Thom space of $\eta$. As in \cite[Theorem 1]{KMT}, this Thom space has the same homotopy type as $L^{2n+1}_p/ L^{2(n-m)-1}_p$. Thus the claim follows.
\end{proof}
\noindent
We also construct two auxiliary maps for use in the proof of duality. For a positive integer $k$, we define the stabilization $\iota_k\colon \mathcal{M}_{m, n} \to \mathcal{M}_{m+k, n+k}$ by
\begin{equation}
    \label{stab}
    \iota_k(f)(t, u) = \left(\|t\|\,f\left(\frac{t}{\|t\|}\right), u\right),
\end{equation}
for $f \in \mathcal{M}_{m, n},\, t\in (\C^{m+1}\times 0) \cap  S^{2(m+k)+1}$ and $u\in (0\times \C^{k}) \cap S^{2(m+k)+1}$. Then for a skew map $\kappa\colon S^{2l+1}\times S^{2m+1} \to S^{2n+1}$ and $s\in S^{2l+1}$, it follows that
\begin{align*}
    \iota_{k}(\overline{\kappa}(\omega\cdot  s))(t,u) &= \left(\|t\|\,\overline{\kappa}(\omega\cdot  s)\left(\frac{t}{\|t\|}\right), u\right)\\
    &= \left(\|t\|\,\omega\cdot  \overline{\kappa}(s)\left(\frac{t}{\|t\|}\right), u\right)\\
    &= \omega\cdot  \left(\|t\|\,\overline{\kappa}(s)\left(\frac{t}{\|t\|}\right), \omega^{-1}\cdot  u\right) = \omega\cdot \left( \iota_{k}(\overline{\kappa}(s))(t, \omega^{-1}\cdot  u)\right).
\end{align*}

\begin{proposition}
    \label{U equiv}
    For a positive integer $N$ with $\ord_p(N) \ge \lfloor l/(p-1)\rfloor+1$, there exists a map $F\colon S^{2l+1}\to U(N)$ such that $F(\omega\cdot s)= \omega^{-1}\cdot F(s)$ for $s\in S^{2l+1}$.
\end{proposition}

\begin{proof}
    By \cite[Theorem 1]{K}, the complex bundle $N \phi^\ast(\xi_{l})$ over $L^{2l+1}_p$ is stably trivial. Moreover, we have $l\le p^{\lfloor l/(p-1)\rfloor+1}$ and so $N \phi^\ast(\xi_{l})$ is trivial by \cite[9.1.5]{Hu}. Then by \eqref{cano const}, this trivialization corresponds to a map $F'\colon S^{2l+1}\to GL_N(\C)$ such that $F'(\omega\cdot s)= \omega^{-1}\cdot F'(s)$, which is equivariantly retracted to $U(N)$. Thus the statement is proved.
\end{proof}
\noindent
Note that $U(N)$ acts on $S^{2N-1}$. Then for $m'\le N-1$, any element $A\in U(N)$ induces a map $A\cdot \colon \mathcal{M}_{m', N-1}\to \mathcal{M}_{m', N-1}$.

We are now ready to establish a duality.

\begin{lemma}
    \label{skew dual}
    Let $N$ be a positive integer with 
    \[
    \ord_p(N) \ge \left\lfloor\frac{m}{p-1}\right\rfloor+1, \quad N\ge \max\{2m+2, n+2, 3m-n+3\}.
    \]
    If a mod $p$ skew map $\kappa\colon S^{2m+1}\times S^{2m+1} \to S^{2n+1}$ exists, then there is a mod $p$ skew map $\kappa^\vee\colon S^{2m+1}\times S^{2(N-n)-3} \to S^{2(N-m)-3}$.
\end{lemma}

\begin{proof}
    By Proposition \ref{skew adj}, a skew map $\kappa$ induces a map $\overline{\kappa}\colon S^{2m+1}\to \mathcal{M}_{m, n}$ such that $\overline{\kappa}(\omega\cdot  s)(t) = \omega\cdot \overline{\kappa}(s)(t) = \overline{\kappa}(s)(\omega\cdot t)$ for $s, t\in S^{2m+1}$. Setting $k = N-n-1$, we construct a map $\hat{\kappa}\colon S^{2m+1}\to \mathcal{M}_{m+k, n+k} = \mathcal{M}_{N+m+n-1, N-1}$ by
    \[
    \hat{\kappa}(s)(t,u) = F(s)\cdot\iota_{k}(\overline{\kappa}(s))(t,u)
    \]
    for $s\in S^{2m+1}, t\in (\C^{m+1}\times 0) \cap S^{2(m+k)+1}$ and $u\in (0\times \C^{k}) \cap S^{2(m+k)+1}$. Then we have
    \begin{align*}
        \hat{\kappa}(\omega\cdot s)(t,u) &= F(\omega\cdot s)\cdot\iota_{k}(\overline{\kappa}(\omega\cdot s))(t,u)\\ 
        &= (\omega^{-1}\cdot F(s))\cdot\omega\cdot \left( \iota_{k}(\overline{\kappa}(s))(t, \omega^{-1}\cdot  u)\right) = \hat{\kappa}(s)(t, \omega^{-1} u).
    \end{align*}

    We now define a map $\iota' \colon \mathcal{M}_{k-1, N-m-2} \to \mathcal{M}_{m+k, N-1}$ by
    \[
    \iota'(g)(t, u) = \left(t, \|u\|\,g\left(\frac{u}{\|u\|}\right)\right),
    \]
    for $g \in \mathcal{M}_{k-1, N-m-2}$, $t\in (\C^{m+1}\times 0) \cap  S^{2(m+k)+1}$ and $u\in (0\times \C^{k}) \cap S^{2(m+k)+1}$. Since $k-1 = N-n-2\ge 0$ and $N-m-2\ge0$, this map is well-defined. We equip $\mathcal{M}_{k-1, N-m-2}$ and $\mathcal{M}_{m+k, N-1}$ with $\Z/p$-actions by
    \[
    \omega\cdot g(u) = g(\omega^{-1}\cdot u), \quad \omega\cdot f(t,u) = f(t, \omega^{-1}\cdot u).
    \]
    With this action, the maps $\iota'$ and $\hat{\kappa}$ are $\Z/p$-equivariant. By \cite[(5.10)]{BS}, there is a commutative diagram
    \[
    \xymatrix{
    [S^{2m+1}, \mathcal{M}_{k-1, N-m-2}] \ar^-{\lambda_\ast}[rr]\ar_{{\iota'}_\ast}[d] && [S^{2m+1}, Q(L^{2(N-m)-3}_p/ L^{2(n-m)-1}_p)] \ar[d]\\
    [S^{2m+1}, \mathcal{M}_{m+k, N-1}] \ar_-{\lambda_\ast}[rr] && [S^{2m+1}, Q(L^{2N-1}_p/ L^{2(n-m)-1}_p)],
    }
    \]
    where $\lambda$ is the map in Proposition \ref{F Q equiv}. Then by assumption,
    \begin{align*}
        2m+1 &< 2m+2\\
        &\le 2N-4m+2n-4 = 4(N-m-2)-2(k-1) \\
        &\le 4(N-1)-2(N+m-n-1) = 4(N-1)-2(m+k)
    \end{align*}
    \noindent
    and so the rows are bijections. Moreover, an argument as in the proof of Proposition \ref{F Q equiv} shows that the right column is induced by the inclusion $L^{2(N-m)-3}_p \hookrightarrow L^{2N-1}_p$. Then since $2m+1\le 2(N-m)-3$, the right column is surjective. We then obtain a map $g \colon S^{2m+1}\to \mathcal{M}_{k-1, N-m-2}$ with $ {\iota'}_\ast(g)\sim \hat{\kappa}$, which can be taken to be $\Z/p$-equivariant (for details, see \cite[Chapter II]{TD}). We now denote by $\mathbf{c}\colon \C^{m+1}\to \C^{m+1}$ the complex conjugate, and define $\overline{\kappa^\vee}\colon S^{2m+1}\to \mathcal{M}_{k-1, N-m-2}$ by $g \circ\mathbf{c}$. Recall that $\mathbf{c}(\omega\cdot s) = \omega^{-1}\cdot \mathbf{c}(s)$. Then it follows that
    \begin{align*}
        \overline{\kappa^\vee}(\omega\cdot s)(u) &= g(\omega^{-1}\cdot \mathbf{c}(s))(u) \\
        &=  \omega^{-1}\cdot g(\mathbf{c}(s))(u) = g(\mathbf{c}(s))(\omega\cdot u) = \overline{\kappa^\vee}(s)(\omega\cdot u).
    \end{align*}
    Thus by Proposition \ref{skew adj}, we obtain a mod $p$ skew map $\kappa^\vee$ as stated.
\end{proof}

\begin{remark}
    As in \cite{HH, Ja2}, an axial map of real projective spaces is identified with a certain injective linear bundle map. Using this property, James \cite{Ja} and Sanderson \cite{Sa} provided a duality of axial maps for real projective spaces. While their arguments cannot be generalized to lens spaces, one may regard Lemma \ref{skew dual} as a $\Z/p$-equivariant analog. From this perspective, $\iota_k$ and $\iota'$ corresponds to the stabilization of bundles, and $F(s)\cdot$ to tensoring with the canonical (real) line bundle.
\end{remark}

\section{$\BP\langle 2\rangle$-cohomology}\label{bp}

In this section, we compute the $2$-truncated Brown-Peterson cohomology $h=\BP\langle 2\rangle$ \cite{Wi1} of lens spaces and their products.

\subsection{$\BP\langle 2\rangle$-cohomology of lens spaces}

Let $h^*$ be a complex oriented cohomology theory. In \cite{Go01}, Gonz\`{a}lez  computed even degrees of $h^\ast(L^{2a+1}_e)$ for $e$ a power of two. His argument applies almost verbatim to the case of mod $p$ lens space, yielding the following result. We assume further that $R=h^\ast(\ast)$ has no torsion. Then for a positive integer $a$, we have
\begin{equation}
    \label{h lens}
    h^\mathrm{even}(L^{2a+1}_p) = R[x]/(x^{a+1}, [p](x)), \quad |x|=2,
\end{equation}
\noindent
where $x$ is the Euler class of the pullbuck $\phi^\ast \xi_{a}$, and $[p](x)$ denotes the $p$-fold formal power sum of $x$. In odd degrees, we have
\begin{equation}
    \label{h lens fund}
    h^{2i+1}(L^{2a+1}_p) =
    \begin{cases}
        R & (i=a)\\
        0 & \text{(else)}.
    \end{cases}    
\end{equation}
\noindent
We also consider the generalized cohomology of the product of lens spaces. For positive integers $a, b$, let $\mathcal{E}^{\ast}$ denote a graded $R$-algebra 
\begin{gather}
     h^\mathrm{even}(L^{2a+1}_p) \otimes_R h^\mathrm{even}(L^{2b+1}_p) = R[x, y]/(x^{a+1}, y^{b+1}, [p](x), [p](y)) \label{h lens prod},
\end{gather}
where $y$ is the Euler class of the pullbuck $\phi^\ast \xi_{b}$. Obviously, there is a cross product $\mathcal{E}^{\ast} \to h^\mathrm{even}(L^{2a+1}_p\times L^{2b+1}_p)$; we prove that this map is injective.
\begin{proposition}
    \label{h lens even}
    $\mathcal{E}^{\ast}$ is the subalgebra of $h^\mathrm{even}(L^{2a+1}_p\times L^{2b+1}_p)$ consisting of elements of even degree less than $2(a+b)+1$.
\end{proposition}

\begin{proof}
    Recall that $R=h^\ast(\ast)$ has no torsion. Then by \cite[Lemma 3]{Mis}, we have a short exact sequence
    \begin{align*}
        0\to \bigoplus_{j+k=2i}h^{j}(L^{2a+1}_p) &\otimes_R h^{k}(L^{2b+1}_p) \to h^{2i}(L^{2a+1}_p\times L^{2b+1}_p) \\
        &\to \bigoplus_{j+k=2i+1} \Tor^R_1(h^{j}(L^{2a+1}_p), h^{k}(L^{2b+1}_p))\to 0.
    \end{align*}
    \noindent
    Observe that all Tor terms are trivial by \eqref{h lens} and \eqref{h lens fund}, obtaining
    \[
    h^\mathrm{even}(L^{2a+1}_p\times L^{2b+1}_p) \cong \mathcal{E}^{\ast} \oplus \left( h^{2a+1}(L^{2a+1}_p) \otimes_R h^{2b+1}(L^{2b+1}_p)\right).
    \]
    Thus the statement follows.
\end{proof}

In what follows, we set $h=\BP\langle 2\rangle$. Namely we have
\[
R = h^\ast(\ast) = \Z_{(p)}[v_1, v_2], \quad |v_1| =-2(p-1) \text{ and } |v_2| =-2(p^2-1),
\]
where $v_1$ and $v_2$ are Hazewinkel generators. Then the formal power series $[p](x) \in h^\ast [[x]]$ is described as $\sum_{l\ge0} a_l x^{(p-1)l+1}$ for $a_l \in h^{-2(p-1)l}$. We list some properties of $[p](x) \in \BP^\ast [[x]]$, which are evidently also valid in $\BP\langle 2\rangle$.
\begin{proposition}
    [\text{cf.\cite[Proposition 1.1]{Jo}, \cite[Lemma 3.17]{Wi2}}]
    \label{px coeff}
    The coefficients $\{a_l\}$ satisfy:
    \begin{enumerate}
        \item $a_0 = p$.
        \item If $(p-1)l+1 \not\equiv 0 \pmod p$, then $a_l\equiv 0 \pmod p$.
        \item $a_1\equiv v_1\pmod p$ and $a_{p+1}\equiv v_2\pmod p$.
    \end{enumerate}
\end{proposition}
\noindent
We also arrange some lemmas on the $\BP\langle 2\rangle$-cohomology of lens spaces.
\begin{lemma}
    \label{lens order}
    For $0\le i \le b$, the order of $x^{i}$ in $h^{2i}(L^{2a+1}_p)$ divides $p^{\left\lfloor (a-i)/(p-1)\right\rfloor+1}$.
\end{lemma}

\begin{proof}
    By \cite[Corollary 2.6]{Go03}, the order of $x^{i}$ in $\BP^\ast(L^{2a+1}_p)$ is $p^{\left\lfloor (a-i)/(p-1)\right\rfloor+1}$. Thus since the projection $\BP \to \BP\langle 2\rangle$ (cf. \cite{Wi1}) induces a natural homomorphism $\BP^\ast(L^{2a+1}_p)\to h^\ast(L^{2a+1}_p)$, the statement is proved.
\end{proof}

\begin{lemma}
    \label{prod ab}
    Let $0\le d\le \min\{a, b\}-1$, and let $s, t$ integers satisfying
    \[
    d+1 = (p^2-1)s + t, \quad 0\le t \le p^2-2.
    \]
    Then there is an isomorphism
    \[
    \mathcal{E}^{2(a+b-d)} \cong \left(\bigoplus_{j=0}^{j=s} (\Z/p^j)^{p^2-1} \right)\oplus (\Z/p^{s+1})^{t}.
    \]
\end{lemma}

\begin{proof}
    Since $h^*=\BP\langle 2\rangle^*$ is a complex oriented cohomology theory, we have a Poincar\'{e} duality (cf. \cite[Corollary 10.13]{Ad})
    \[
    h^{2(a+b-d)}(L^{2a+1}_p\times L^{2b+1}_p) \cong h_{2(d+1)}(L^{2a+1}_p\times L^{2b+1}_p).
    \]
    Then by $d\le \min\{a, b\}-1$, the natural map $L^{2a+1}_p\times L^{2b+1}_p \to B\Z/p\times B\Z/p$ is $2(d+1)$-connected, and the RHS is isomorphic to $h_{2(d+1)}(B\Z/p\times B\Z/p)$. By \cite[Theorem 6.8]{JWY}, we obtain
    \[
    h_{2(d+1)}(B\Z/p\times B\Z/p) \cong h_{2(d+1)}(\wedge^2 B\Z/p) \cong \left(\bigoplus_{j=0}^{j=s} (\Z/p^j)^{p^2-1} \right)\oplus (\Z/p^{s+1})^{t}.
    \]
    Thus by Proposition \ref{h lens even}, the proof is finished.
\end{proof}

\subsection{Computation of $\mathcal{E}^{\ast}$}

We provide the module structure of $\mathcal{E}^{2(a+b-d)}$ under the assumptions $p-1\le a\le b$ and $0\le d\le a-1$. For simplicity, we denote $\gamma_i := x^{a-i}y^{b-d+i}$ for $0\le i \le d$ and $0$ for $i>d$. We also set $\chi(i) := \left\lfloor i/(p-1)\right\rfloor-\left\lfloor i/p(p-1)\right\rfloor$.

\begin{theorem}
    \label{prod mod}
    For $p-1\le a\le b$ and $0\le d\le a-1$, the module $\mathcal{E}^{2(a+b-d)}$ is isomorphic to $\langle \gamma_0, \cdots, \gamma_d \mid R_0, \cdots  R_d \rangle$, where
    \[
    R_i =\begin{cases}
    p^{\left\lfloor i/p(p-1)\right\rfloor+1} \sum_{j\ge 0} \dbinom{\chi(i)+j-1}{j}\gamma_{i+(p-1)j} & (i< (d+1)-\left\lfloor\dfrac{d+1}{p+1}\right\rfloor)\\
    p^{\left\lfloor (d-i)/(p-1)\right\rfloor+1}\gamma_i & (\text{else}.)
\end{cases}
\]
\end{theorem}
\noindent
Note that this representation is a mod $p$ analog of the results of Davis \cite{D}. We follow him in broad outline, but give different proofs of the individual results.

We first reduce $v_1$ to simplify the subsequent computations. We denote by $A$ the cohomology ring $h^{\ast}(\mathbb{CP}^{a}) =R[x]/(x^{a+1})$. Note that the quotient $\phi\colon L^{2a+1}_p \to \mathbb{CP}^{a}$ induces the projection $\phi^\ast \colon A\twoheadrightarrow R[x]/(x^{a+1}, [p](x))$.

\begin{lemma}
    \label{v1 red}
    If $a\ge p-1$, then there exists a unit $u\in A$ such that
    \begin{equation}
        \label{px red}
        u\cdot [p](x) = c_0 x+ v_1 x^{p} + \sum_{l\ge 1} c_l v^l_2 x^{(p^2-1)l+1}\quad\text{ for } c_l\in \Z_{(p)}.
    \end{equation}
    \noindent
    The coefficients $\{c_l\}$ satisfy:
    \begin{enumerate}
        \item $\ord_p(c_0) = 1$, $c_1 \in \Z_{(p)}^{\times}$, and
        \item $c_l \equiv 0 \pmod p$ if $l \not\equiv 1 \pmod p$.
    \end{enumerate}
\end{lemma}

\begin{proof}
    Let $A^0$ denote the degree-zero subalgebra of $A$. Then there exists $f\in A^0$ such that $x\cdot f = [p](x)$. We set
    \[
    \varsigma= x^{p-1}v_1,\quad \tau= x^{p^2-1}v_2\quad\text{and}\quad B = \Z_{(p)}[\tau]/(\tau^{\lceil (a+1)/(p^2-1)\rceil}).
    \]
    Then $A^0$ is thought as a $B$-module. Observe that $B$ is a local ring with maximal ideal $\mathfrak{m} = \{\sum b_k \tau^k \mid b_0 \equiv 0 \pmod p\}$, and the residue field $B/\mathfrak{m}$ is $\Z/p$. It is easy to check that
    \[
    (B/\mathfrak{m}) \otimes_{B} A^0 \cong \Z/p[\varsigma]/(\varsigma^{\lceil(a+1)/(p-1)\rceil}).
    \]
    We write $f$ as a $\Z_{(p)}$-linear combination $\sum f_{j,k} \varsigma^j\tau^k$. By Proposition \ref{px coeff}, we have $f_{0, 0} = p$ and $f_{1,0}\equiv f_{0,1} \equiv 1\pmod p$ Then the image of $f$ in $(B/\mathfrak{m}) \otimes_{B} A^0$ is described as $\overline{f} = \varsigma + (\text{higher terms})$. Regarding $A^0/(f)$ as a $B$-algebra, we have
    \begin{align*}
        (A^0/(f))/\mathfrak{m}(A^0/(f)) &\cong (B/\mathfrak{m}) \otimes_{B} A^0/(f)\\
         &\cong \Z/p[\varsigma]/(\varsigma^{\lceil(a+1)/(p-1)\rceil}, \overline{f}) \cong \Z/p
    \end{align*}
    \noindent
    Then by Nakayama's lemma, $A^0/(f)$ is generated by $1$ as a $B$-module, and we obtain elements $t = \sum_{l\ge 1} c_l \tau^l \in B$ and $u = \sum_{j,k \ge 0} u_{j,k} \varsigma^j \tau^k\in A^0$ such that $\varsigma+ t = u\cdot f \in A^0$. Then we have $u_{1,0}f_{0,0}+ u_{0,0}f_{1,0} = 1$, and so $u_{0,0}\equiv 1 \pmod p$. Thus $u$ is a unit and $u\cdot [p](x) = x\cdot(u\cdot f)$ gives an equation \eqref{px red}.
    
    We show that $\{c_l\}$ satisfies (1) and (2). Since $c_0 = u_{0,0}f_{0,0}$ and $c_1 = u_{0,1}f_{0,0}+u_{0,0}f_{0,1}$, (1) is proved. We note that 
    \[
    (p-1)j+(p^2-1)k+1 \equiv (p-1)(j+k)+1 \equiv -(j+k)+1\pmod p, 
    \]
    so by Proposition \ref{px coeff} (2) we have $u_{j, k}\equiv 0 \pmod p$ whenever $j+k\not\equiv 1\pmod p$. Then by induction, we obtain $u_{0, k} \equiv 0 \pmod p$ for $k\not\equiv 0 \pmod p$. Thus since
    \[
    c_l = \sum_{k=0}^{l} u_{0, k}f_{0, l-k},
    \]
    (2) is also proved.
\end{proof}
\noindent
We now provide a simplified description of $\mathcal{E}^{\ast}$.
\begin{corollary}
    \label{prod red v1}
    If $a, b \ge p-1$, then
    \[
    \mathcal{E}^{\ast} = \Z_{(p)}[x, y, v_2]/\left(x^{a+1}, y^{b+1}, (xy)^p\sum_{s\ge 0} c_l v_2^l \left(x^{(p^2-1)l+(1-p)}-y^{(p^2-1)l+(1-p)}\right)\right)
    \]
    with $c_0 = p$, $c_1 \in \Z_{(p)}^{\times}$ and $c_s \equiv 0 \pmod p$ if $(p^2-1)l+1 \not\equiv 0 \pmod p$.
\end{corollary}

\begin{proof}
    By Lemma \ref{v1 red} we have
    \[
    y^p (c_0 x + \sum_{l\ge 1} c_l v^l_2 x^{(p^2-1)l+1}) = -v_1 x^p y^p = x^p (c_0 y + \sum_{l\ge 1} c_l v^l_2 y^{(p^2-1)l+1}),
    \]
    so we obtain the identity. Since $\ord_p(c_0) = 1$, we may set $c_0 = p$.
\end{proof}

We then reduce $v_2$ to derive relations in the module $\mathcal{E}^{2(a+b-d)}$. Hereafter we assume $p-1<a<b$, and we set $z= x^{-1}y$ and $w = v_2y^{p^2-1}$. Then by Corollary \ref{prod red v1}, any element in $\mathcal{E}^{2(a+b-d)}$ is a $\Z_{(p)}$-linear combination of $(x^a y^{b-d})z^j w^k$, and we get a surjective homomorphism of $\Z_{(p)}$-modules
\[
\varpi_d \colon \Z_{(p)}((z))[w] \to \mathcal{E}^{2(a+b-d)},\quad z^j w^k \mapsto v_2^j x^{a-j} y^{b-d+j+(p^2-1)k}.
\]
Note that
\begin{equation}
    \label{varpi W}
    \varpi_d (z^j w^k) = v_2^k x^{a-j} y^{b-d+j+(p^2-1)k} = v_2^k \varpi_{d-(p^2-1)k} (z^j).
\end{equation}
\noindent
We now set $\theta = z^{p-1}$. For an integer $q$, we consider a formal power series
\[
\rho_q := (1-\theta)^{\lfloor q/p\rfloor}\left(\frac{\theta}{1-\theta}\right)^q.
\]
It is obvious that $\varpi_d (\rho_q) = 0$ for $q<0$. Observe also that the $z$-adic valuation of $\rho_q$ is $(p-1)q$, and so $\varpi_d (\rho_q) = 0$ whenever $(p-1)q> d$.

\begin{lemma}
    \label{theta rho 2}
    For integers $q$ and $m$, the formal power series $(\theta^{-1}+\cdots+\theta^{-m})\cdot \rho_q$ is described as a $\Z$-linear combination of $\rho_{q-j}$ with $0\le j\le m$. If $m\equiv 0 \pmod p$, then the coefficient of $\rho_{q-j}$ is divisible by $p$ for $0\le j\le q-p\lfloor q/p\rfloor$.
\end{lemma}

\begin{proof}
    Throughout this proof, we assume $\binom{k}{l} = 0$ for $l>k$. By definition, we have
    \[
    \theta^{-1}\rho_q =
    \begin{cases}
        \rho_{q-1} & (q\equiv 0\pmod p)\\
        \rho_{q}+\rho_{q-1} & (q \not\equiv 0\pmod p).
    \end{cases}
    \]
    Then the first statement immediately follows. Moreover, second statement immediately follows for $q\equiv 0 \pmod p$. For $q\not\equiv 0 \pmod p$ and $1\le n\le m$, this identity also yields
    \[
    \theta^{-n} \rho_q = \sum_{j=0}^{q-p\lfloor q/p\rfloor-1} \binom{n}{j} \rho_{q-j} + \binom{n-1}{q-p\lfloor q/p\rfloor-1} \rho_{q-p\lfloor q/p\rfloor}+\text{(lower terms)}.
    \]
    Then since 
    \[
    \sum_{n=1}^{m} \binom{n}{j} =
    \begin{cases}
        m & (j=0) \\
        \binom{m+1}{j+1} & (j\ge 1),
    \end{cases}
    \]
    we obtain
    \begin{align*}
        (\theta^{-1}+\cdots+\theta^{-m})\cdot \rho_q = m \cdot\rho_q &+ \sum_{j=1}^{q-p\lfloor q/p\rfloor-1} \binom{m+1}{j+1} \cdot\rho_{q-j}\\
        &+ \binom{m}{q-p\lfloor q/p\rfloor} \rho_{q-p\lfloor q/p\rfloor}+ \text{(lower terms)}.
    \end{align*}
    Thus since $j+1\le q-p\lfloor q/p\rfloor < p$, the second statement is proved.
\end{proof}

\begin{lemma}
    \label{rho image}
    If $p-1\le a\le b$ and $0\le d\le a-1$, then $p^{(\lfloor q/p\rfloor+1)} \cdot\varpi_d (\rho_q)=0$ in $\mathcal{E}^{2(a+b-d)}$ for any $0\le q$.
\end{lemma}

\begin{proof}
    If $q \ge \lfloor (d+1)/(p-1)\rfloor+1$, then $q(p-1)>d$ and so $\varpi_d (\rho_q) = 0$. We now assume $0\le q \le \lfloor (d+1)/(p-1)\rfloor$, and proceed by induction on $d$. If $d\le p^2-2$, then any element in $\mathcal{E}^{2(a+b-d)}$ is of order $p$ by Lemma \ref{prod ab}, obtaining $p \cdot \varpi_d (\rho_q)=0$. Suppose that the statement holds for $d\le n-(p^2-1)$. Since
    \[
    \frac{x^{(p^2-1)l+(1-p)}-y^{(p^2-1)l+(1-p)}}{x^{1-p}-y^{1-p}} = - y^{(p^2-1)l}(\theta^{-1}+\cdots+\theta^{-(p+1)l+1}),
    \]
    by Corollary \ref{prod red v1} we have
    \[
    p^{(\lfloor q/p\rfloor+1)}\cdot \varpi_n (\rho_q) - \sum_{l\ge 1} p^{(\lfloor q/p\rfloor)} c_l \cdot \varpi_n \left(w^l (\theta^{-1}+\cdots+ \theta^{-(p+1)l+1}) \rho_q \right) = 0.
    \]
    By \eqref{varpi W} and Lemma \ref{theta rho 2}, the image $\varpi_n \left(w^l (\theta^{-1}+\cdots+ \theta^{-(p+1)l+1}) \rho_q \right)$ is described as a linear combination of $w^l \varpi_{n-(p^2-1)l} (\rho_{q-j})$ for $0\le j\le  (p+1)l-1$. Recall that $c_l \equiv 0 \pmod p$ if $(p^2-1)l+1 \not\equiv 0 \pmod p$. If $(p^2-1)l+1 \equiv 0 \pmod p$, then we have $(p+1)l-1 \equiv 0 \pmod p$. Also by Lemma \ref{theta rho 2}, the coefficient of $\rho_{q-j}$ in $(\theta^{-1}+\cdots+ \theta^{-(p+1)l+1})\cdot \rho_q$ is divisible by $p$ for $j\le q-p\lfloor q/p\rfloor$. In either case, by the induction hypothesis we get
    \[
    p^{(\lfloor q/p\rfloor)} c_l \cdot \varpi_n \left(w^l (\theta^{-1}+\cdots+ \theta^{-(p+1)l+1}) \rho_q \right) = 0.
    \]
    Thus we obtain $p^{(\lfloor q/p\rfloor+1)}\cdot \varpi_d (\rho_q)=0$ for $d=n$, finishing the proof.
\end{proof}

We are now ready to prove Theorem \ref{prod mod}.

\begin{proof}[Proof of Theorem \ref{prod mod}]
    For each $i$, we may uniquely take integers $q, r$ to satisfy $i = q(p-1)+r$ and $0\le r\le p-2$. Then by Lemma \ref{rho image} and similar arguments, we obtain $p^{(\lfloor q/p\rfloor+1)} \cdot\varpi_d (z^r \rho_q)=0$ in $\mathcal{E}^{2(a+b-d)}$. We have
    \begin{align*}
        \varpi_d (z^r \rho_q) &= \varpi_d \left(z^r(1-\theta)^{\lfloor q/p\rfloor}\left(\frac{\theta}{1-\theta}\right)^q\right)\\
        &= \varpi_d \left(z^{(q(p-1)+r)}\left(\frac{1}{1-z^{p-1}}\right)^{(q-\lfloor q/p\rfloor)}\right)\\
        &=\sum_{j\ge 0} \dbinom{(q-\lfloor q/p\rfloor)+j-1}{j}\gamma_{(q(p-1)+r)+(p-1)j}\\
        &= \sum_{j\ge 0} \dbinom{\chi(i)+j-1}{j}\gamma_{i+(p-1)j},
    \end{align*}
    \noindent
    and so the first part of the relation is proved. On the other hand, Lemma \ref{lens order} ensures the second part. We now have a surjection $\langle \gamma_0, \cdots, \gamma_d \mid R_0, \cdots  R_d \rangle \hookrightarrow \mathcal{E}^{2(a+b-d)}$. Let $d+1 = (p^2-1)s + t, 0\le t \le p^2-2$ and observe that
    \[
    \langle \gamma_0, \cdots, \gamma_d \mid R_0, \cdots  R_d \rangle \cong \left(\bigoplus_{j=0}^{j=s} (\Z/p^j)^{p^2-1} \right)\oplus (\Z/p^{s+1})^{t}.
    \]
    Then by Lemma \ref{prod ab}, the above surjection is an isomorphism. Thus the proof is completed.
\end{proof}

\section{A strong lower bound}\label{lb}

In this section, we prove Theorem \ref{main 1}. We first describe our strategy for the proof. Suppose that there exists an axial map $\mu\colon L^{2m+1}_p\times L^{2m+1}_p \to L^{2n+1}_p.$ By Proposition \ref{axial skew} and Lemma \ref{skew dual}, we would have an another axial map $\mu^\vee\colon L^{2m+1}_p\times L^{2(N-n)-3}_p \to L^{2(N-m)-3}_p$, where $N$ is a positive integer with sufficiently large $p$-exponent. Let 
\[
a = m,\quad b = N-n-2\quad \text{ and } d = 2m-n-1,
\]
so that the dual axial map is rephrased as $\mu^\vee\colon L^{2a+1}_p\times L^{2b+1}_p\to L^{2(a+b-d)-1}_p$. By assuming $p-1\le a$ and $0\le d\le a-1$, all computations in Section \ref{bp} are now applicable. If we denote the generator $x\in h^2 (L^{2(a+b-d)-1}_p)$ as in \eqref{h lens}, then the image $(\mu^\vee)^\ast({x})$ is of the form $x+uy$ in \eqref{h lens prod}, where $u$ is a unit and will be omitted in the following argument. We now consider the image $\mu^\ast({x}^{a+b-d})$ in $\mathcal{E}^{2(a+b-d)}$. Let 
\[
\chi' = \chi'(i) :=\begin{cases}
    \chi(i-(p-1)) & (i\ge p-1)\\
    0 &  (i\le p-2)
\end{cases}
\]
Using the notation $i = q(p-1)+r, 0\le r\le p-2$, we have $\chi' = (q-1) - \lfloor(q-1)/p\rfloor$ for $q\ge 1$. We also write $\sigma: = (1-z^{p-1})/(1-z) = (1+z+\cdots+z^{p-2})$.

\begin{lemma}
    \label{coeff 1}
    If there exists an integer $0\le i< (d+1)-\lfloor(d+1)/(p+1)\rfloor$ such that $[z^{a+(p-1)\chi'-i}](1-z)^{-(a-\chi'+1)}\sigma^{\chi'}$ is not divisible by $p^{\lfloor q/p\rfloor+1}$, then there is no axial map $\mu\colon L^{2m+1}_p\times L^{2m+1}_p \to L^{2n+1}_p$.
\end{lemma}

\begin{proof}
    Recall that the image $(\mu^\vee)^\ast({x}^{a+b-d})$ is now described as $ \varpi_d(z^{d-b}(1+z)^{a+b-d})$. Then by Theorem \ref{prod mod}, we have a $\Z_{(p)}$-linear combination
\[
\varpi_d(z^{d-b}(1+z)^{a+b-d}) = \sum_{i=0}^{d} e_i R_i.
\]
We now recall the notation $\theta = z^{p-1}$ and $\rho_q := (1-\theta)^{\lfloor q/p\rfloor}(\theta/1-\theta)^q $. By the definition of $\varpi_d$, it follows that
\[
\varpi_d(z^{d-b}(1+z)^{a+b-d}(1-\theta)^{\chi'}) = \varpi_d(\sum_{i=0}^{d} e_i z^r\rho_q R_i(1-\theta)^{\chi'}).
\]
Observe that, for an integer $j$,
\[
[z^j] z^{r}\rho_{q} R_j(1-\theta)^{\chi'} =
\begin{cases}
    1 & (j = q(p-1)+r = i) \\
    0 & \text{(else).}
\end{cases}
\]
Then we get
\begin{align*}
    e_i &= [z^i] z^{d-b}(1+z)^{a+b-d}(1-\theta)^{\chi'} \\
    &= [z^i] (-1)^{d-b+1} z^{d-b}(1-z)^{a+b-d}(1-\theta)^{\chi'} \\
    &= [z^{i+b-d}] (-1)^{d-b+1} (1-z)^{a+b-d}(1-\theta)^{\chi'}.
\end{align*}
Since the polynomial $(1-z)^{a+b-d}(1-\theta)^{\chi'}$ is of degree $a+b-d+(p-1)\chi'$, we have
\begin{align*}
    &[z^{i+b-d}] (-1)^{d-b+1} (1-z)^{a+b-d}(1-\theta)^{\chi'} \\
    &= [z^{a+(p-1)\chi'-i}](-1)^{d-b+1} (-1)^{a+b-d}(1-z)^{a+b-d}(1-\theta)^{\chi'}\\
    &= [z^{a+(p-1)\chi'-i}](-1)^{a+1} (1-z)^{a+b-d}(1-\theta)^{\chi'}\\
    &= [z^{a+(p-1)\chi'-i}](-1)^{a+1} (1-z)^{N-a+\chi'-1}\sigma^{\chi'}.
\end{align*}
\noindent
Recall that we may assume that $\ord_{p}(N) > \lfloor q/p\rfloor+1$. A simple computation on binomial coefficients gives
\[
(1-z)^{N-a+\chi'-1}\equiv (1-z)^{-(a-\chi'+1)} \pmod {p^{\lfloor q/p\rfloor+1}},
\]
obtaining
\[
e_i \equiv [z^{a+(p-1)\chi'-i}](-1)^{a+1} (1-z)^{-(a-\chi'+1)}\sigma^{\chi'} \pmod {p^{\lfloor q/p\rfloor+1}}.
\]
If $[z^{a+(p-1)\chi'-i}](1-z)^{-(a-\chi'+1)}\sigma^{\chi'}\not\equiv 0 \pmod {p^{\lfloor q/p\rfloor+1}}$, then so is $e_i$. By Theorem \ref{prod mod} we get $\sum_{i=0}^{d} e_i R_i\neq 0$, which contradicts to $(\mu^\vee)^\ast({x}^{a+b-d}) = 0$ by \eqref{h lens}. Thus it follows that there is no axial maps $\mu^\vee\colon L^{2a+1}_p\times L^{2b+1}_p\to L^{2(a+b-d)-1}$, proving the statement.
\end{proof}

We now aim to compute the $p$-exponent of $[z^{a+(p-1)\chi'-i}](1-z)^{-(a-\chi'+1)}\sigma^{\chi'}$ in a special case, which is more complicated than the $p=2$ case \cite[Section 2]{D}. We recall the notation $s = s(k) =\ord_p\binom{2k}{k}$. The following proposition is central to the computation of the $p$-exponent.

\begin{proposition}
    \label{coeff 2}
    For $k$ with $s(k)\ge 1$, let $u\ge 0$ be the minimal integer such that
    \[
    [z^{k-u}](1-z)^{-(k+2p-3)}\sigma^{(p-1)s}\not\equiv 0 \pmod {p^{s+1}}.
    \]
    Then there are inequalities $0\le u\le (p-1)s+2p-4$.
\end{proposition}

\begin{proof}
    We consider a formal power series
    \[
    f(z) = \sum_{j\ge 0} \binom{(p-1)s + \displaystyle\frac{j-k}{p-1}}{(p-1)s}z^j.
    \]
    By \cite[Corollary 4.3.1]{St}, this power series is described as $P(z)/(1-z)^{(p-1)s+1}$ with a polynomial $P(z)$ of degree $\le (p-1)s$. For $1\le l\le (p-1)s$, observe that 
    \[
    [z^{k-(p-1)l}]f(z) =  \binom{(p-1)s - l}{(p-1)s} = 0.
    \]
    We now consider the Hadamard product
    \[
    g(z) = f(z)\odot (1-z)^{-(k+1)} = \sum_{j\ge 0} \binom{(p-1)s + \displaystyle\frac{j-k}{p-1}}{(p-1)s} \binom{k+j}{k}z^j.
    \]
    Then since $1=(1-z)^{k+1}\cdot(1-z)^{-(k+1)}$ is a polynomial of degree $0$, $h(z) = (1-z)^{(p-1)s+k+1}$ is a polynomial of degree $\le (p-1)s$ by \cite[Corollary 4.2.4]{St}. We also have
    \begin{align*}
        &\left((1-z)^{2p-4}\cdot h(z)\right)(1-z)^{-(k+2p-3)}\sigma^{(p-1)s}\\
        &= \left((1-z)^{(p-1)s+k+2p-3}g(z)\right)(1-z)^{-(k+2p-3)}\sigma^{(p-1)s}\\
        &= g(z)(1-z)^{(p-1)s}\sigma^{(p-1)s} \\
        &= g(z)(1-\theta)^{(p-1)s}.
    \end{align*}
    By the above observation, we obtain
    \[ 
    [z^k]g(z)(1-\theta)^{(p-1)s} = [z^k]f(z) = \binom{(p-1)s}{(p-1)s}\binom{2k}{k}\not\equiv 0 \pmod {p^{s+1}}.
    \]
    Then since $(1-z)^{2p-4}\cdot h(z)$ is a polynomial of degree $\le (p-1)s+2p-4$, there is an integer $0\le u \le(p-1)s+2p-4$ such that $[z^k] z^u (1-z)^{-(k+2p-3)}\sigma^{(p-1)s} \not\equiv 0 \pmod {p^{s+1}}$. Thus the statement is proved.
\end{proof}
\noindent
For $u$ as above, we take a tuple of integers $(q', r', r)$ to satisfy
\begin{equation}
    \label{u q r}
    u+1 = ((q'-s)(p-2)+r')(p-1)+((p-2)-r),\, s\le q' \,\text{ and }\, 0\le r, r' \le p-2.
\end{equation}
If $(q'-s)(p-2)+r' \equiv 0 \pmod {p-2}$, then we set
\[
r' =
\begin{cases}
    p-2 & (r = p-2) \\
    0 & (r \le p-3)
\end{cases}
\]
so that the choice of a tuple is unique for each $k$. We now consider
\begin{gather*}
    \alpha(k):= q'(p-1)+r',\\
    \beta(k) = (2p-4)+(p-2)(\alpha-(p-1)s)-u = (p-1)+r-r'.
\end{gather*}
\noindent
Then since
\[
\left\lfloor\dfrac{u+1}{p-1}\right\rfloor = (q'-s)(p-2)+r'\quad\text{ and }\quad
\left\lfloor\dfrac{u+1}{(p-1)(p-2)}\right\rfloor = q'-s +\delta_u,
\]
we get
\begin{gather*}
    \alpha= q'(p-1)+r' = (p-1)s+ \left\lfloor\dfrac{u+1}{p-1}\right\rfloor+\left\lfloor\dfrac{u+1}{(p-1)(p-2)}\right\rfloor - \delta_u\\
    \beta= (\alpha(k)-(p-1)s+2)(p-2)-u,
\end{gather*}
\noindent
as in \eqref{alpha beta}. We now provide a proof of Theorem \ref{main 1}.

\begin{proof}[Proof of Theorem \ref{main 1}]
We first check that $[z^k](1-z)^{-(k+\beta+1)}\sigma^{\alpha}\not\equiv 0 \pmod {p^{s+1}}$. Observe that $0\le \beta \le 2p-4$, and $(1-z)^{2p-4-\beta}\sigma^{\alpha-(p-1)s}$ is a polynomial of degree $u$. For $k$ with $s(k)\ge1$, by Proposition \ref{coeff 2} we have
\begin{align*}
    &[z^k](1-z)^{-(k+\beta+1)}\sigma^{\alpha}\\
    = &[z^k]\left((1-z)^{-(k+2p-3)}\sigma^{(p-1)s}\right)(1-z)^{2p-4-\beta}\sigma^{\alpha-(p-1)s} \\
    \equiv &[z^{k-u}]\left((1-z)^{-(k+2p-3)}\sigma^{(p-1)s}\right)[z^u](1-z)^{2p-4-\beta}\sigma^{\alpha-(p-1)s}\\
    \equiv &[z^{k-u}]\left((1-z)^{-(k+2p-3)}\sigma^{(p-1)s}\right)\cdot 1\\
    \not\equiv &0 \pmod {p^{s+1}}.
\end{align*}
\noindent
For $k$ with $s(k)=0$, we also have
\[
[z^k](1-z)^{-(k+\beta+1)}\sigma^{\alpha} = [z^k](1-z)^{-(k+1)} = \binom{2k}{k}\not\equiv 0 \pmod {p^{s+1}}.
\]

To apply Lemma \ref{coeff 1}, let
\[
a = k+\alpha+\beta = k+ (q'+1)(p-1)+r\quad\text{ and }\quad i= p\alpha+\beta.
\]
Then for $s\ge1$, it follows that
\[
a = k+ (q'+1)(p-1)+r,\quad i = (q'p+r'+1)(p-1)+r,
\]
and so
\begin{gather*}
    \chi'(i) = \chi(i-(p-1)) = q'(p-1)+r' = \alpha,\\
    a-\chi'+1 = k+\beta+1,\\
    a+(p-1)\chi'-i = (k+\alpha+\beta)+(p-1)\alpha-(p\alpha+\beta)=k.
\end{gather*}
\noindent
Remark that these equations hold also for $s = 0$. In the notation of Lemma \ref{coeff 1}, the integer $\lfloor q/p\rfloor$ corresponds to $q'$, and so $\lfloor q/p\rfloor \ge s$ by \eqref{u q r}. By setting $d =  (p+1)\alpha +\beta +\lfloor\beta/p\rfloor$, we obtain
\begin{align*}
    d+1 - \left\lfloor\frac{d+1}{p+1}\right\rfloor 
    &= (p+1)\alpha+\beta+1+\left\lfloor\frac{\beta}{p}\right\rfloor - \left(\alpha+\left\lfloor\frac{\beta+1+\lfloor\beta/p\rfloor}{p+1}\right\rfloor\right)\\
    &= p\alpha + \beta +1 +\left(\left\lfloor\frac{\beta}{p}\right\rfloor- \left\lfloor\frac{\beta+1+\lfloor\beta/p\rfloor}{p+1}\right\rfloor\right)\\
    &\ge p\alpha + \beta +1 +\left(\left\lfloor\frac{\beta}{p}\right\rfloor- \left\lfloor\frac{1+((p+1)\beta/p)}{p+1}\right\rfloor\right)\\
    &\ge p\alpha + \beta +1 +\left(\left\lfloor\frac{\beta}{p}\right\rfloor- \left\lfloor\frac{1}{p+1}+\frac{\beta}{p}\right\rfloor\right)\\
    &= p\alpha + \beta +1 = i+1. 
\end{align*}
\noindent
Observe that
\[
m = a = k+\alpha+\beta,\quad\text{ and }\quad n = 2a-d-1 = 2k-(p-1)\alpha+\left(\beta-\left\lfloor\dfrac{\beta}{p}\right\rfloor\right)-1
\]
All the hypotheses of Lemma \ref{coeff 1} are now satisfied, so there is no axial map $\mu \colon L^{2m+1}_p\times L^{2m+1}_p \to L^{2n+1}_p$. Thus by Theorem \ref{lens lb}, we obtain $\TC(L^{2m+1}_p) \ge 2n+3$, completing the proof.
\end{proof}

We now return to the two functions $D_p(m)$ and $E_p(m)$ considered in Section \ref{intro}. By using Corollary \ref{mod p}, the latter is rephrased as
\[
E_p(m) = \max\left\{2(l+m)+1 \;\middle|\; 0\le l\le m,\ord_p{\binom{l+m}{m}} = 0 \right\}.
\]
\begin{corollary}
    For $m \ge p-1$, there are inequalities $L^{2m+1}_p \ge D_p(m)\ge E_p(m)$.
\end{corollary}

\begin{proof}
    By Theorem \ref{main 1} and Proposition \ref{lens mono}, for each $m$ there exists an integer $k$ such that
    \begin{align*}
        \TC(L^{2m+1}_p) &\ge \TC(L^{2(k+\alpha(k)+\beta(k))+1}_p) \\
        &\ge 4k-2(p-1)\alpha(k)+2\left(\beta(k)-\left\lfloor\dfrac{\beta(k)}{p}\right\rfloor\right)+1 = D_p(m),
    \end{align*}
    \noindent
    obtaining the first inequality. By Kummer's theorem, $\ord_p{\binom{l+m}{m}} = 0$ if and only if there is no carry of $l+m$ in base $p$. Thus, for the largest such $l\le m$, all digits of $l+m$ in its $p$-adic expansion are even. Setting $k' = (l+m)/2$, we have $\ord_p{\binom{2k'}{k'}} = 0$ and then $\alpha(k') =  \beta(k')=0$. Thus it follows that
    \[
    D_p(m) \ge 4k'+1 = 2(l+m)+1 = E_p(m),
    \]
    obtaining the second inequality.
\end{proof}

We also give a simple lower bound that we shall use in the next section. 

\begin{corollary}
    \label{crude lb}
    For an integer $m\ge p^3$, let
    \[
    l = m+(p^2+p+1)\lfloor \log_p m\rfloor+4p+1.
    \]
    Then there is an inequality $\TC(L^{2l+1}_p)> 4m+1$.
\end{corollary}
\noindent
We recall an auxiliary inequality. For $k\in \N$, we have $s(k)\le \lfloor \log_p k\rfloor +1$ by Kummer's theorem.

\begin{proof}
    Let $k = m+p^2 \lfloor \log_p m\rfloor$. As in \eqref{alpha beta}, we have
    \begin{align*}
        \alpha(k) &=  (p-1)s(k)+\left\lfloor\dfrac{u+1}{p-1}\right\rfloor+\left\lfloor\dfrac{u+1}{(p-1)(p-2)}\right\rfloor-\delta_u\\
        &\le (p-1)s(k)+\dfrac{u+1}{p-2}-\delta_u\\
        &\le (p-1)s(k)+\dfrac{(p-1)s(k)+2p-3}{p-2}\\
        &\le (p+1)s(k)+3.
    \end{align*}
    \noindent
    Here we apply Proposition \ref{coeff 2} for $s(k)\ge 1$. Note that $k/m \le 1+ (p^2\log_p m)/m$, and the RHS is strongly decreasing as a function of $m$ for $m > e$. Then since $1+ (p^2\log_p p^3)/p^3 = 1+3/p < p$, it follows that $k < pm$ and
    \[
    \alpha(k) \le (p+1)s(k)+3 \le (p+1)(\lfloor \log_p m\rfloor +2)+3 = (p+1)(\lfloor \log_p m\rfloor)+(2p+5).
    \]
    It is obvious that $\beta(k)-\lfloor\beta(k)/{p}\rfloor\ge 0$, so we get
    \begin{align*}
        &4k-2(p-1)\alpha(k)+2\left(\beta(k)-\left\lfloor\dfrac{\beta(k)}{p}\right\rfloor\right)+1 \\
        &\ge 4k-2(p-1)\alpha(k)\\
        &\ge 4 (m+p^2 \lfloor \log_p m\rfloor) -2(p-1)\left((p+1)(\lfloor \log_p m\rfloor)+(2p+5)\right)\\
        &= 4m+(2p^2+2)\lfloor \log_p m\rfloor - 2(2p^2+3p-5).
    \end{align*}
    \noindent
    For $m \ge p^3$, we have
    \[
    (2p^2+2)\lfloor \log_p m\rfloor - 2(2p^2+3p-5) \ge 3(2p^2+2)-2(2p^2+3p-5) = 3p^2-6p+16>1.
    \]
    Then by applying Theorem \ref{main 1}, we obtain $\TC(L^{2(k+\alpha(k)+\beta(k))+1})>4m+1$. Recall that $\beta(k)\le 2p-4$, and so
    \begin{align*}
        k+\alpha(k)+\beta(k) &\le (m+p^2 \lfloor \log_p m\rfloor) + \left((p+1)(\lfloor \log_p m\rfloor)+(2p+5)\right) + 2p-4 \\
        &= m+(p^2+p+1)\lfloor \log_p m\rfloor+4p+1.
    \end{align*}
    \noindent
    Thus by Proposition \ref{lens mono}, the statement is proved.
\end{proof}
\noindent
The gap observed at $p=3,\,m = 242 = 3^5-1$ in Table \ref{ex intro} can be explained as follows.

\begin{example}
    \label{p i 1}
    For an integer $i\ge 5$, let $m = (p^i-1)-((p^2+p+1)i+4p+1)$. Observe that $p^{i-1}\le m \le p^i-1$, and so
    \begin{align*}
        &m+(p^2+p+1)\lfloor \log_p m\rfloor+4p+1\\
        &= (p^i-1)-((p^2+p+1)i+4p+1) + (p^2+p+1)i + 4p+1 = p^i-1.
    \end{align*}
    Thus by Corollary \ref{crude lb} we obtain $\TC(L^{2(p^i-1)+1}) > 4m+1$. Note that the lower bound obtained by Corollary \ref{mod p} is $2(p^i-1)+1$.
\end{example}

\section{Topological complexity sequences}\label{seq}

In this section, we use the preceding results to estimate the growth function $\alpha_G(n) = |\{k\ge 1\mid\TC^k(G)\le n\}|$ for a nontrivial finite group $G$. We begin by recalling basic proprties of $\TC^k(G) = \TC(B_k G)$. For a group $G$, its \emph{cohomological dimension} is the maximal integer $n$ such that $H^n(G; M)\neq 0$ for some $G$-modules $M$. It is well known that, if $G$ has a torsion, then its cohomological dimension is infinite.

\begin{proposition}
    [\text{\cite[Theorem 1.2, Corollary 2.2]{KM}}]
    \label{tc seq bound}
    If $G$ has infinite cohomological dimension, then the sequence $\{\TC^k(G)\}$ is weakly increasing and unbounded. Moreover, there are inequalities
    \[
    k\le \TC^k(G) \le 2k.
    \]
\end{proposition}
\noindent
Farber, Grant, Lupton and Oprea \cite{FGLO1,FGLO2} introduced $\mathcal{D}$-topological complexity to compute the topological complexity of aspherical spaces. This invariant encodes information about $\pi_1$ more explicitly.

\begin{definition}
    [\text{\cite[Definition 2.3.1]{FGLO1}}]
    \label{dtc}
    For a space $X$, the $\mathcal{D}$-topological complexity $\TCD(X)$ is defined as the minimal integer $n$ such that $X^2$ is covered by $n+1$ open sets $U_0,\cdots, U_n$ with the property that for each $i=0,\ldots,n$ and every choice of basepoint $u_i\in U_i$, the natural map $\pi_1(U_i,u_i)\to\pi_1(X^2,u_i)$ has image contained in a subgroup conjugate to the diagonal subgroup of $\pi_1(X^2,u_i)\cong\pi_1(X)\times\pi_1(X)$. If uch an integer does not exist, then we set $\TC^\mathcal{D}(X)=\infty$.
\end{definition}

\begin{proposition}
    [\text{\cite[Proposition 2.4]{FGLO2}}]
    \label{dtc tc}
  For a connected, locally path-connected and semi-locally simply-connected space $X$, one has
  \[
    \TCD(X)\le\TC(X).
  \]
\end{proposition}
\begin{remark}
    The lower bound in Theorem \ref{lens lb} is in fact $\TCD(L^{2m+1}_p)$, so the theorem is a special case of Proposition \ref{dtc tc}.
\end{remark}

\begin{proposition}
    [\text{\cite[Proposition 2.6]{FGLO2}}]
    \label{dtc iso}
    Let be $f\colon X\to Y$ be a map that induces a $\pi_1$-isomorphism $f_\ast\colon \pi_1(X)\xrightarrow{\sim}\pi_1(Y)$. Then 
    \[
    \TCD(X)\le \TCD(Y).
    \]
\end{proposition}
\noindent
We now turn to known results for $\TCD(B_kG)$. Since the universal cover $E_kG$ is a $(k-1)$-connected complex of dimension $k$, we can sharpen the general estimate for $\TCD(B_kG)$. For details, see \cite[Section 7]{EFMO}.

\begin{proposition}
    [\text{\cite[Proposition 3.6]{KM}}]
    \label{dtc tc 2}
    Let $G$ be a group of infinite cohomological dimension, and let $k\ge 2$. Then
  \[
    \TCD(B_kG)\ge k\quad\text{and}\quad\TC^k(G)\le\TCD(B_kG)+1.
  \]
  Moreover, if $\TCD(B_kG)\ge k+1$, then
  \[
    \TC^k(G)=\TCD(B_kG).
  \]
\end{proposition}
\noindent
The proof of the above proposition applies verbatim to the following statement.
\begin{lemma}
    \label{dtc tc 3}
    For $n\ge 0$, one has
    \[
    \TC(L^{2m+1}_p)-1 \le \TCD(L^{2m+1}_p) \le \TC(L^{2m+1}_p).
    \]
\end{lemma}
\noindent
For a group $G$ and its subgroup $H$, we consider the action of $H\times H$ on $G$ given by
\begin{equation}
  \label{action}
  (x,y)\cdot z=xzy^{-1}
\end{equation}
for $(x,y)\in H\times H$ and $z\in G$. We say that $H$ has \emph{diagonal stabilizers} if $xzy^{-1}=z$ implies $x=y$. For example, if $H$ has order two, then it has diagonal stabilizers. Indeed, for the nontrivial element of $y\in H$, we have $1\cdot z\cdot y^{-1}\neq z$ for any $z\in G$.

\begin{proposition}
    [\text{\cite[Proposition 3.8]{KM}}]
    \label{dtc stab}
  Let $G$ be a group, and let $H$ be a subgroup of $G$ having diagonal stabilizers. Then
  \[
    \TC^\mathcal{D}(B_kH)\le\TC^\mathcal{D}(B_kG).
  \]
\end{proposition}
\noindent
We show that, for any nontrivial finite group $G$ there exists a nontrivial subgroup $H$ having diagonal stabilizers.

\begin{lemma}
    \label{stab p}
    For a nontrivial finite group $G$, let $p$ be the minimal prime dividing $|G|$. Then any subgroup $H$ of order $p$ has diagonal stabilizers.
\end{lemma}

\begin{proof}
    If $xzy^{-1}=z$ for some nontrivial elements $(x,y)\in H\times H$ and $z\in G$, then one has $z^{-1} x^i z = (z^{-1}x z)^{i} = y^i$ and so the conjugation by $z^{-1}$ induces an isomorphism $\langle x \rangle \cong \langle y \rangle$. Since $H$ has order $p$, it is a cyclic group generated by $x$. Therefore $H$ has diagonal stabilizers if and only if the normalizer $N_H(G)$ coincides with the centralizer $C_H(G)$. By N/C theorem, the quotient $N_H(G)/C_H(G)$ is isomorphic to a subgroup $Q$ of $\mathrm{Aut}(H) \cong \Z/(p-1)$. Since we set $p$ as the minimal prime dividing $|G|$, $Q$ must be trivial. Thus $N_H(G)=C_H(G)$ and the statement is proved.
\end{proof}

We now proceed to the proof of Theorem \ref{main 2}.

\begin{proof}[proof of Theorem \ref{main 2}]
    For $G$ of even order, the statement is proved in \cite[Corollary 1.5]{KM}. We then assume $|G|$ to be odd, and let $p$ be the minimal odd prime dividing $|G|$. By Lemma \ref{stab p}, $G$ has a subgroup $H$ of order $p$ with diagonal stabilizers. Then by Proposition \ref{dtc tc} and Lemma \ref{dtc stab} we have
    \[
    \TCD(B_k H) \le \TCD(B_k G) \le \TC^k(G).
    \]
    For an integer $l\ge 0$, we have $\cat(L^{2l+1}_p)=2l+1$ and so the classifying map $L^{2l+1}\to B\Z/p$ is lifted by the canonical map $B_{2l+1} \Z/p \to B\Z/p$ (cf. \cite[Theorem 11]{Sv}). This lift is obviously a $\pi_1$-isomorphism, and by Proposition \ref{dtc iso} and Lemma \ref{dtc tc 3} we get
    \[
    \TC(L^{2l+1}_p)-1 \le \TCD(L^{2l+1}_p) \le \TCD(B_{2l+1} H).
    \]

    For an integer $m\ge p^3$, let $l = m+(p^2+p+1)\lfloor \log_p m\rfloor+4p+1$. Then by Corollary \ref{crude lb}, one has
    \[
    4m < \TC(L^{2l+1}_p)-1 \le \TCD(B_{2l+1} H) \le \TC^{2l+1}(G).
    \]
    By Proposition \ref{tc seq bound}, it follows that $\alpha_G(4m+i)\le \alpha_G(4m+4)$ for $0\le i \le 3$. Setting $n = 4m+i$, we obtain
    \begin{align*}
        \alpha_G(n) \le \alpha_G(4m+4) \le 2\left(\left\lfloor \dfrac{n}{4}\right\rfloor+1\right)+(p^2+p+1)\left\lfloor \log_p \left(\left\lfloor \dfrac{n}{4}\right\rfloor+1\right) \right\rfloor + 4p+1.
    \end{align*}
    \noindent
    On the other hand, for $n \le \lfloor n/2\rfloor$ we have $\TC^{n'}(G) \le 2\lfloor n/2\rfloor \le n$ by Proposition \ref{tc seq bound}, and we get $\lfloor n/2\rfloor \le \alpha_G(n)$. Thus since
    \[
    \lim_{n\to\infty}\frac{\left\lfloor \log_p \left(\left\lfloor \dfrac{n}{4}\right\rfloor+1\right) \right\rfloor}{n} =  \lim_{n\to\infty}\frac{ \log_p \left( \dfrac{n}{4}+1\right) }{n} =0,
    \]
    we obtain
    \[
    \lim_{n\to\infty}\frac{\alpha_G(n)}{n}= \lim_{n\to\infty}\frac{2\cdot\left\lfloor \dfrac{n}{4}\right\rfloor}{n} = \frac{1}{2}
    \]
    as stated.
\end{proof}

\section{Final remarks}\label{rem}

We conclude this paper with some remarks on our results, and some open problems regarding the topological complexity of non-simply connected spaces. We hope that these problems precipitate further research.

First, we admit that our lower bound in Theorem \ref{main 1} may not be the strongest that can be obtained by $\BP$-cohomology. For $p=2$, it is shown in \cite{D} that using $\BP$ does not improve on the lower bound obtained with $\BP\langle 2 \rangle$, whose argument applies verbatim to $p\ge 3$. This suggests that refining the strategy used to prove the theorem may yield a sharper lower bound.
\begin{problem}
    Establish a sharper lower bound of $\TC({L^{2m+1}_p})$ than Theorem \ref{main 1}.
\end{problem}

In this paper, we do not address the difference $\TC({L^{2m+1}_p})-\TC({L^{2m-1}_p})$. This difference is non-negative by Proposition \ref{lens mono}. Nevertheless, we do not know whether it is positive for any $m$, or $\TC({L^{2m+1}_p}) = \TC({L^{2m-1}_p})$ for some $m$.

\begin{problem}
    Does $\TC({L^{2m+1}_p})>\TC({L^{2m-1}_p})$ holds for any $m\ge 0$? If so, is the difference bounded?
\end{problem}
\noindent
An analogous question arises for the growth function $\alpha_G(n)$.

\begin{problem}
  Does there exist a group $G$ of infinite cohomological dimension such that the sequence $\{\alpha_G(n+1)-\alpha_G(n)\}_{n\ge 1}$ is bounded?
\end{problem}

Finally, we mention further generalizations to address various types of motion planning problem. There have been many analogs of topological complexity considered. The most significant one is the sequential (or higher) topological complexity introduced by Rudyak \cite{R}, which arose from the robot motion planning passing through several intermediate points. For a space $X$ and an integer $r\ge 2$, the \emph{$r$-th sequential topological complexity} $\TC_r(X)$ is defined as the minimal integer $n$ such that $X^r$ is covered by $n+1$ open sets admitting local section of
\[
\Pi_r\colon \mathcal{P}X \to X^r,\quad\gamma \mapsto \left(\gamma(0),\gamma(\frac{1}{r-1}),\cdots,\gamma(1) \right).
\]
Farber and Oprea \cite{FO} asked:
\begin{question}
    \label{growth}
    For which space $X$, is the formal series $\sum_{r=1}^{\infty}\TC_{r+1}(X)z^{r}$ a rational function $P(z)/{(1-z)^2}$ such that $P(z)$ is a polynomial with $P(1)= \cat(X)$?
\end{question}
\noindent
Notice that there exists a family of spaces not satisfying the above condition \cite{FKS}. The computation of Farber and Grant \cite{FG} is generalized in \cite{ACGHV,Dau}, obtaining that Question \ref{growth} is affirmative for $X = L^{2k+1}_p$ with $s(k)=0$.

\begin{problem}
    Is Question \ref{growth} true for any $L^{2m+1}_p$?
\end{problem}
\noindent
Extending our method to $r\ge 3$ would require careful handling of ``higher axial maps'' and more involved computations. $\BP\langle 2\rangle$ alone may not suffice for this purpose, in which case the higher truncation might be needed. We may also consider the $r$-th growth function
\[
  \alpha_G^r\colon\N\to\Z,\quad n\mapsto|\{k\ge 1\mid\TC_r(B_n G)\le n\}|.
\]
Analogous to the $r=2$ case, we have $\lfloor n/r \rfloor \le \alpha_G^r(n)\le n$.

\begin{problem}
  Does
  \[
    \lim_{n\to\infty}\frac{\alpha_G^r(n)}{n}=\frac{1}{r}
  \]
  hold for every finite group $G$?
\end{problem}


\begin{thebibliography}{99}

\bibitem{Ad} J. F. Adams, Stable homotopy and generalised homology, Chicago Lectures in Math., University of Chicago Press, Chicago, Ill.-London, 1974. x+373 pp.

\bibitem{BS}  J. C. Becker and R. E. Schultz, Equivariant function spaces and stable homotopy theory. I, Comment. Math. Helv. \textbf{49} (1974), 1–34.

\bibitem{BCE} Z. B\l aszczyk, J. G. Carrasquel-Vera and A. Espinosa Baro, On the sectional category of subgroup inclusions and Adamson cohomology theory, J. Pure Appl. Algebra \textbf{226} (2022), no. 6, Paper No. 106959, 18 pp.

\bibitem{ACGHV} N. Cadavid-Aguilar, D. Cohen, J. Gonz\'{a}lez, S. Hughes and L. Vandembroucq, On the higher topological complexity of manifolds with abelian fundamental group, J Appl. and Comput. Topology \textbf{10}, 4 (2026).

\bibitem{CV} D. C. Cohen and L. Vandembroucq, On the topological complexity of manifolds with abelian fundamental group, Forum Math. \textbf{33} (2021), no. 6, 1403–1421.

\bibitem{CF} A. Costa and M. Farber, Motion planning in spaces with small fundamental groups, Commun. Contemp. Math. \textbf{12} (2010), no. 1, 107–119.

\bibitem{Dau} N. Daundkar, Group actions and higher topological complexity of lens spaces, J. Appl. Comput. Topol. \textbf{8} (2024), no. 7, 2051–2067.

\bibitem{D} D.M. Davis, A strong nonimmersion theorem for real projective spaces, Ann. of Math. (2) \textbf{120} (1984), no. 3, 517-528.

\bibitem{D91} D. M. Davis, Immersions of projective spaces: a historical survey, Algebraic topology (Oaxtepec, 1991), 31–37, Contemp. Math., 146, American Mathematical Society, Providence, RI, 1993.

\bibitem{TD} T. tom Dieck, Transformation groups, De Gruyter Stud. Math., 8, Walter de Gruyter \& Co., Berlin, 1987. x+312 pp.

\bibitem{Dr1} A. Dranishnikov, Distributional topological complexity of groups, \texttt{arXiv:2404.03041}.

\bibitem{Dr2} A. Dranishnikov, On topological complexity of hyperbolic groups, Proc. Amer. Math. Soc. \textbf{148} (2020), 4547-4556.

\bibitem{DS} A. Dranishnikov and R. Sadykov, The topological complexity of the free product, Math. Z. \textbf{293} (2019), no. 1-2, 407-416.

\bibitem{EFMO} A. Espinosa Baro, M. Farber, S. Mescher and J. Oprea, Sequential topological complexity of aspherical spaces and sectional categories of subgroup inclusions, Math. Ann. \textbf{391} (2025), no. 3, 4555–4605.

\bibitem{F} M. Farber, Topological complexity of motion planning, Discrete Comput. Geom. \textbf{29} (2003), no. 2, 211–221.

\bibitem{FG} M. Farber and M. Grant, Robot motion planning, weights of cohomology classes, and cohomology operations, Proc. Amer. Math. Soc. \textbf{136} (2008), no. 9, 3339–3349.

\bibitem{FGLO1} M. Farber, M. Grant, G. Lupton, and J. Oprea, Bredon cohomology and robot motion planning, Algebr. Geom. Topol. \textbf{19} (2019), 2023-2059.

\bibitem{FGLO2} M. Farber, M. Grant, G. Lupton, and J. Oprea, An upper bound for topological complexity, Topology Appl. \textbf{225} (2019), 109-125.

\bibitem{FKS} M. Farber, D. Kishimoto and D. Stanley, Generating functions and topological complexity, Topology Appl. \textbf{278} (2020), 107235, 5 pp.

\bibitem{FM} M. Farber and S. Mescher, On the topological complexity of aspherical spaces, J. Topol. Anal. \textbf{12} (2020), no. 2, 293–319.

\bibitem{FO} M. Farber and J. Oprea, Higher topological complexity of aspherical spaces, Topology Appl. \textbf{258} (2019), 142–160.

\bibitem{FTY} M. Farber, S. Tabachnikov, and S. Yuzvinsky, Motion Planning in projective spaces, IMRN \textbf{34} (2003), 1853-1870.

\bibitem{GV} J. M. Garc\'{i}a Calcines and L. Vandembroucq, Topological complexity and the homotopy cofibre of the diagonal map, Math. Z. \textbf{274} (2013), no. 1-2, 145–165.

\bibitem{Go01} J. Gonz\`{a}lez, Connective K-theoretic Euler classes and non-immersions of 2k-lens spaces, J. London Math. Soc. (2) \textbf{63} (2001), no. 1, 247–256.

\bibitem{Go03} J. Gonz\`{a}lez, A generalized Conner-Floyd conjecture and the immersion problem for low 2-torsion lens spaces, Topology \textbf{42} (2003), no. 4, 907–927.

\bibitem{Go05} J. Gonz\`{a}lez, Topological robotics in lens spaces, Math. Proc. Cambridge Philos. Soc. \textbf{139} (2005), no. 3, 469–485.

\bibitem{GL} J. Gonz\`{a}lez and P. Landweber, Symmetric topological complexity of projective and lens spaces, Algebr. Geom. Topol. \textbf{9} (2009), no. 1, 473–494.

\bibitem{GVe} J. Gonz\`{a}lez and M. Velasco, Complex-projective and lens product spaces, Bol. Soc. Mat. Mex. (3) \textbf{20} (2014), no. 2, 319–333.

\bibitem{GVW} J. Gonz\`{a}lez, M. Velasco and W. S. Wilson, Biequivariant maps on spheres and topological complexity of lens spaces, Commun. Contemp. Math. \textbf{15} (2013), no. 3, 1250051, 33 pp.

\bibitem{GZ} J. Gonz\`{a}lez, L. Zárate, BP-theoretic instabilities to the motion planning problem in $4$-torsion lens spaces, Osaka J. Math. \textbf{43} (2006), no. 3, 581–596.

\bibitem{Gr1} M. Grant, Parametrised topological complexity of group epimorphisms, Topol. Methods Nonlinear Anal. \textbf{60} (2022), no. 1, 287-303.

\bibitem{Gr2} M. Grant and D. Recio-Mitter, Topological complexity of subgroups of Artin's braid groups, in “Topological Complexity and Related Topics”, M. Grant, G. Lupton and L. Vandembroucq (eds), Contemp. Math. \textbf{702} (2018), 165-176.

\bibitem{HH} A. Haefliger and M. W. Hirsch, Immersions in the stable range, Ann. of Math. (2) \textbf{75} (1962), 231–241.

\bibitem{Hu} D. Husemoller, Fibre bundles, McGraw-Hill Book Co., New York-London-Sydney, 1966. xiv+300 pp.

\bibitem{IM} N. Iwase and Y. Miyata, Topological complexity of $S^3/Q_8$ as fibrewise L-S category, Topol. Methods Nonlinear Anal. \textbf{62} (2023), no. 1, 239–265.

\bibitem{Ja} I. M. James, On the immersion problem for real projective spaces, Bull. Amer. Math. Soc. \textbf{69} (1963), 231–238.

\bibitem{Ja2} I. M. James, The space of bundle maps, Topology \textbf{2} (1963), 45–59.

\bibitem{Jo} D. C. Johnson, On the $[p]$-series in Brown-Peterson homology, J. Pure Appl. Algebra \textbf{48} (1987), no. 3, 263–270.

\bibitem{JWY} D. C. Johnson, W. S. Wilson and D. Y. Yan, Brown-Peterson homology of elementary $p$-groups. II, Topology Appl. \textbf{59} (1994), no. 2, 117–136.

\bibitem{K} T. Kambe, The structure of $K_\Lambda$-rings of the lens space and their applications, J. Math. Soc. Japan \textbf{18} (1966), 135–146.

\bibitem{KMT} T. Kambe, H. Matsunaga and H. Toda, A note on stunted lens space, J. Math. Kyoto Univ. \textbf{5} (1966), 143–149.

\bibitem{KM} D. Kishimoto and Y. Minowa, Topological complexity sequences of groups, in press.

\bibitem{Kn1} B. Knudsen, The topological complexity of pure graph braid groups is stably maximal, Forum Math. Sigma \textbf{10} (2022), e93.

\bibitem{Kn2} B. Knudsen, On the stabilization of the topological complexity of graph braid groups, J. Appl. Comp. Topology \textbf{10} (2026), Article: 9.

\bibitem{Min} Y. Minowa, On the topological complexity of non-simply connected spaces, \texttt{arXiv:2603.09407}.

\bibitem{Mis} G. Mislin, \"{U}ber die K\"{u}nneth-Formel f\"{u}r ausserordentliche Cohomologie, Comment. Math. Helv. \textbf{44} (1969), 371–380.

\bibitem{R}  Y. B. Rudyak, On higher analogs of topological complexity, Topology Appl. \textbf{157} (2010), no. 5, 916–920.

\bibitem{Sa} B. J. Sanderson, A non-immersion theorem for real projective space, Topology \textbf{2} (1963), 209–211.

\bibitem{St} R. P. Stanley, Enumerative combinatorics. Vol. 1., Cambridge Stud. Adv. Math., 49, Cambridge University Press, Cambridge, 1997. xii+325 pp.

\bibitem{Sv} A. S. \v{S}varc, The genus of a fibered space, Trudy Moskov. Mat. Ob\v{s}\v{c}. \textbf{10} (1961), 217-272.

\bibitem{Wi1} W. S. Wilson, The $\Omega$-spectrum for Brown-Peterson cohomology. II,  Amer. J. Math. \textbf{97} (1975), 101–123.

\bibitem{Wi2} W. S. Wilson, Brown-Peterson homology: an introduction and sampler, CBMS Regional Conf. Ser. in Math., 48, Conference Board of the Mathematical Sciences, Washington, DC, 1982. v+86 pp.

\end{thebibliography}
\end{document}